\documentclass[11pt,reqno,oneside]{amsart}
\usepackage[a4paper,left=25mm,right=25mm,top=24mm,bottom=36mm,
            headheight=14pt,headsep=6mm]{geometry}
\usepackage[T1]{fontenc}
\usepackage{lmodern}
\usepackage{amsmath,amssymb}
\usepackage[expansion=false]{microtype}
\usepackage{needspace}
\usepackage[hidelinks,bookmarksnumbered=true,pdfencoding=auto]{hyperref}
\hypersetup{
  pdftitle={The maximum of the torsion function on polygons of prescribed area},
  pdfauthor={Chen Su},
  pdfsubject={A sharp polygonal isoperimetric inequality},
  pdfkeywords={torsion function, mean exit time, polygon, conformal mapping}
}

\newtheorem{theorem}{Theorem}[section]
\newtheorem{lemma}[theorem]{Lemma}
\newtheorem{proposition}[theorem]{Proposition}
\numberwithin{equation}{section}

\newcommand{\D}{\mathbb{D}}
\newcommand{\T}{\mathbb{T}}
\newcommand{\R}{\mathcal{R}}
\newcommand{\Tor}{\mathcal{T}}
\newcommand{\E}{\mathbb{E}}
\newcommand{\Prob}{\mathbb{P}}
\newcommand{\av}[1]{\big\langle #1\big\rangle}
\newcommand{\re}{\operatorname{Re}}
\newcommand{\Per}{\operatorname{Per}}
\newcommand{\doi}[1]{\href{https://doi.org/#1}{doi:#1}}
\newcommand{\arxiv}[1]{\href{https://arxiv.org/abs/#1}{arXiv:#1}}
\newcommand{\thmref}[1]{Theorem~\ref{#1}}
\newcommand{\lemref}[1]{Lemma~\ref{#1}}
\newcommand{\propref}[1]{Proposition~\ref{#1}}
\newcommand{\secref}[1]{Section~\ref{#1}}
\newcommand{\topic}[1]{\par\smallskip\noindent\emph{#1.}\space}

\allowdisplaybreaks[1]
\title[The maximum of the torsion function on polygons]
  {The maximum of the torsion function\\ on polygons of prescribed area}
\author{Chen Su}
\address{School of Mathematics, Hunan University, Changsha, Hunan, China}
\email{suchen051108@gmail.com}

\begin{document}
\begin{abstract}
Among simple polygons $P$ of prescribed area with at most $n$ sides, the
regular $n$-gon uniquely maximizes the $L^\infty$ norm of the Dirichlet
torsion function $u_P$, up to congruence.
Equivalently, it maximizes the mean exit time of planar Brownian motion
when the starting point is chosen optimally. For $n\ge5$, every simple
polygon with fewer than $n$ strictly convex vertices falls short of the
regular $n$-gon by at least $n^{-4}$ in the ratio
$4\pi\lVert u_P\rVert_\infty/|P|$, regardless of the number of reflex vertices.
This order is sharp even for nonconvex $n$-gons. The proof for convex
polygons expresses the deficit as a radial integral with a sign-changing
weight. Comparing the circular means of $|f'|^2$ and $(\log|f'|)^2$ for
maps onto the two polygons reduces both parts of the integral to estimates
on the first $n-1$ Fourier moments of the turning angles.
\end{abstract}
\maketitle

\section{Introduction}\label{sec:intro}

How long can planar Brownian motion be expected to stay in a polygon if
we may choose both the polygon and the starting point, subject to a
prescribed area and a bound on the number of sides? Let $P$ be the
bounded domain enclosed by a simple closed polygonal curve. Its torsion
function $u_P\in H^1_0(P)$ solves
\begin{equation}\label{eq:pde}
  -\Delta u_P=1 \quad\text{in }P,\qquad u_P=0 \quad\text{on }\partial P.
\end{equation}
The exterior cone condition gives continuity up to the boundary, and the
strong maximum principle gives $u_P>0$ in $P$. For Brownian motion with
generator $\Delta/2$ and first exit time $\tau_P$, Dynkin's formula gives
\begin{equation}\label{eq:exit}
  2u_P(a)=\E_a\tau_P=\int_0^\infty\Prob_a(\tau_P>t)\,dt.
\end{equation}
One may first stop on smooth subdomains exhausting $P$ and then use
boundary continuity and monotone convergence. The optimal mean exit time
in $P$ is therefore $2M(P)$, where $M(P)=\max_{a\in P}u_P(a)$.

Since $u_{\lambda P}(\lambda a)=\lambda^2u_P(a)$ for $\lambda>0$, put
\[
  \R(P,a)=\frac{4\pi u_P(a)}{|P|},\qquad
  \R(P)=\max_{a\in P}\R(P,a).
\]
For a disk this last ratio is one. Throughout, we merge consecutive
collinear sides before counting sides or vertices.

\begin{theorem}\label{th:main}
Let $n\ge3$ be an integer and let $P$ be a simple planar polygon with at
most $n$ sides, counting consecutive collinear sides as one. Let $R_n$ be
a regular $n$-gon of area $|P|$ with center $o$. For $Q=P,R_n$, let $u_Q$
solve $-\Delta u_Q=1$ in $Q$ with zero Dirichlet data and write
$M(Q)=\max_Q u_Q$. Set $\gamma_n=\R(R_n,o)=4\pi u_{R_n}(o)/|R_n|$. Then
\begin{equation}\label{eq:main}
  M(P)\le M(R_n)=u_{R_n}(o)=\frac{|P|}{4\pi}\,\gamma_n.
\end{equation}
Equality holds if and only if $P$ is congruent to $R_n$.
\end{theorem}

The series for $\gamma_n$ is given in \eqref{eq:regular}. For example,
the sharp bound for triangles is $|P|/(9\sqrt3)$. Indeed, in an
equilateral triangle of altitude $h_0$, the distances $d_1,d_2,d_3$ to
the side lines sum to $h_0$ and their gradients have pairwise inner
products $-1/2$. Thus $u=d_1d_2d_3/h_0$, with maximum $h_0^2/27$.
See also Alabert, Farr\'{e} and Roy \cite[Theorem~1]{AFR} for the exit time.

Even when the total number of sides is unbounded, controlling the number
of strictly convex vertices gives a quantitative separation from $R_n$.

\begin{theorem}\label{th:gap}
Let $n\ge5$ be an integer and let $P$ be a simple planar polygon.
Suppose that $\ell(P)\le n-1$, where $\ell(P)$ counts the
\emph{strictly convex} vertices, those with interior angle less than
$\pi$. There is no restriction on the number of reflex vertices. Let
$R_n$ be a regular $n$-gon of area $|P|$. For $Q=P,R_n$, write $M(Q)$
for the maximum of the solution of $-\Delta u_Q=1$ in $Q$ with zero
Dirichlet data. For the center $o$ of $R_n$, set
$\gamma_n=4\pi u_{R_n}(o)/|R_n|$ and write $\R(P)=4\pi M(P)/|P|$. Then
\begin{equation}\label{eq:gap}
  \gamma_n-\R(P)\ge\frac{1}{n^4},\qquad
  M(R_n)-M(P)\ge\frac{|P|}{4\pi n^4}.
\end{equation}
The power of $n$ is optimal even among nonconvex simple polygons with
exactly $n$ sides.
\end{theorem}

\subsection{Related results}\label{sub:related}
\emph{The disk and the regular polygon.}
Without a restriction on the number of sides, the natural comparison
domain is the disk $B_R(0)$ with $R=\sqrt{|P|/\pi}$. Talenti's
rearrangement theorem \cite[Theorem~1]{Talenti} with right-hand side one
gives $M(P)\le u_{B_R(0)}(0)=|P|/(4\pi)$. There is also a comparison at
each time $t>0$. The multiple integral rearrangement inequalities of
Luttinger and of Brascamp, Lieb and Luttinger \cite{Lutt,BLL} give
$\Prob_a(\tau_P>t)\le\Prob_0(\tau_{B_R(0)}>t)$ for every $a\in P$, as
explained by Carroll \cite[\S4.1]{Carroll}. Integrating in time
recovers the bound for $M(P)$. Ba\~{n}uelos and M\'{e}ndez-Hern\'{a}ndez
\cite{BMH} extended the survival probability comparison to a class of
L\'{e}vy processes by symmetrizing both the process and the domain.

Kim \cite[Theorem~1.1]{Kim} bounded the disk deficit $1-\R(P)$ from
below by a constant times the cube of the Fraenkel asymmetry.
A cubic bound also follows from the quantitative Talenti inequality
of Amato, Barbato, Masiello and Paoli \cite{ABMP}. Indeed, let
$u_P^\sharp$ be the Schwarz rearrangement of $u_P$. Talenti's proof
shows that $u_{B_R(0)}-u_P^\sharp$ is radially nonincreasing
\cite[\S1.1]{ALM}, so its uniform norm equals $u_{B_R(0)}(0)-M(P)$.
For constant datum and $p=\infty$, the sharp
stability theorem of Acampora, Lamboley and Mazari-Fouquer \cite{ALM}
gives a quadratic bound.
The distinction between the two comparison domains matters even for
large $n$. To pass from the disk to $R_n$ one has to subtract
$1-\gamma_n$, of order $n^{-3}$, from the disk deficit. The gap in
\thmref{th:gap} is one order smaller.

Ba\~{n}uelos \cite[slide~35]{Ban} proposed a polygonal analogue of the
survival probability comparison. For an $n$-gon $P$ the question is whether
\[
  \sup_{a\in P}\Prob_a(\tau_P>t)\le\Prob_o(\tau_{R_n}>t)
  \qquad\text{for every }t>0.
\]
Rolling \cite[eq.~(1.5) and Corollary~1.6 of the preprint]{Rolling}
proved this for triangles and quadrilaterals, more generally for symmetric
stable processes. For $n\ge5$, \thmref{th:main} gives the corresponding
comparison of first moments. Here the supremum over starting points is
taken after integration in time. Our argument does not give a comparison
at each fixed time.

\topic{Steiner symmetrization for three and four sides}%
The upper bound in \eqref{eq:main} for triangles and quadrilaterals also
follows from the elliptic theory of Steiner symmetrization. Alvino, Lions
and Trombetti \cite[\S III.1, Theorem~11 and the remarks following it]{ALT}
obtained comparison results by a semigroup argument. Alvino, D\'{i}az, Lions
and Trombetti \cite[Theorem~1.1 and Remark~3.4]{ADLT} gave a level set
proof. The extension in Remark~3.4 is relevant here since the sections
of a polygon generally have variable length.

Indeed, write $P_y=\{x:(x,y)\in P\}$ and let $P^\#$ be obtained by
centering each horizontal section on the vertical axis. For a bounded
convex polygon the section length is continuous and piecewise affine in
the interior of the projection, hence locally Lipschitz there. Taking
the identity coefficient matrix and the constant datum one in
\cite[eq.~(1.12) and Remark~3.4]{ADLT} gives
\[
  \int_0^s u_P^*(\sigma,y)\,d\sigma
  \le\int_0^s u_{P^\#}^*(\sigma,y)\,d\sigma,\qquad
  0<s<|P_y|,
\]
where the stars denote decreasing rearrangement in $x$ alone. Dividing
by $s$ and letting $s\downarrow0$ compares the essential suprema on the
two sections. Taking the essential supremum in $y$ and using continuity
gives $M(P)\le M(P^\#)$.

One symmetrization suffices to reduce a nonconvex quadrilateral to a
convex one. Its convex hull is a triangle of height $H$ with a base of
length $b$ joining the two neighbors of the reflex vertex. Take this
base on $y=0$ and let $h\in(0,H)$ be the height of the reflex vertex.
Subtracting the sections of the missing triangle gives
$|P_y|=b(1-y/H)-b(1-y/h)_+$ for $0<y<H$. This length is locally
Lipschitz, so the same comparison applies, and the centered sections
form a convex kite.

Successive Steiner symmetrizations take a triangle to an equilateral
triangle and a convex quadrilateral, via a rectangle, to a square.
These constructions go back to P\'{o}lya \cite{Polya48} and are described
in \cite[p.~158]{PS}. See Henrot \cite{Henrot} for the reduction to a
rectangle and Rolling \cite[\S4 of the preprint]{Rolling} for both
convergence arguments. To pass to the limit, place the symmetrized
polygons $P_j$ so that their closures converge in Hausdorff distance
to $\overline{R_n}$ with $o=0$. If this distance is $\delta_j$ and the
inradius of $R_n$ is $\rho$, then $P_j\subset(1+\delta_j/\rho)R_n$
by convexity and the inclusion $B_\rho(0)\subset R_n$. Domain
monotonicity and scaling give
$M(P)\le M(P_j)\le(1+\delta_j/\rho)^2M(R_n)$. For rectangles of sides
$a$ and $1/a$, Lotoreichik and Morin \cite[Theorem~5]{LM} obtained the
explicit lower bound $(a^2-1)^2/[24(1+a^4)]$ for the difference between
the maxima on the unit square and on the rectangle. In
\secref{sec:finish} we use Rolling's comparison and a short-time
argument to treat equality. For $n\ge5$ the difficulty is to reach $R_n$
without increasing the number of sides.

\topic{Comparisons within the regular family}%
The location of the maximum on $R_n$ already follows from the
square-root concavity theorem of Makar-Limanov \cite{ML}, in the form
of Kennington \cite[Theorem~4.1(ii)]{Kennington}. Indeed, $R_n$ is
bounded and convex and the datum is constant. The average of the $n$
rotates of any point about $o$ is $o$, so concavity of $\sqrt{u_{R_n}}$
and rotational invariance give $u_{R_n}(o)\ge u_{R_n}(a)$ for every
$a\in R_n$. Markowsky \cite[Example~6]{Markowsky} computed the mean
exit time from the center of a regular polygon of unit circumradius.
See also Coffey \cite[eq.~(1.1)]{Coffey} and Keady \cite{Kreg} for the
hypergeometric representation of the central value. To compare
different side counts one must account for the change of area. At
fixed area, $M(R_{n-1})<M(R_n)$ for $n\ge4$ follows also from
\thmref{th:main}, since $R_{n-1}$ is admissible and cannot realize
equality. \lemref{lem:gamma} gives the leading term $12\zeta(3)n^{-4}$
of $\gamma_n-\gamma_{n-1}$. This difference determines the scale of
the examples in \secref{sec:finish}.

\topic{Torsional rigidity and the maximum}%
The polygonal Saint-Venant problem of P\'{o}lya and Szeg\H{o}
\cite[p.~158]{PS} concerns the torsional rigidity $\Tor(P)=\int_P u_P$.
For convex $n$-gons, Fragal\`{a}, Gazzola and Lamboley \cite[eq.~(14)]{FGL}
proved $\Tor(P)<\Tor(R_n)$ when the perimeter ratio
$\Per(P)/\Per(R_n)$ exceeds an explicit threshold. Keady
\cite{Ktan,Kreg} obtained lower bounds on tangential and regular
polygons. Gui, Hu, Li and Zhang \cite{GHLZ} proved that $\Tor(R_n)$
increases strictly with $n$ at fixed area. Gui, Hu and Li \cite{GHL}
proved a quantitative upper bound with equality at $R_n$ in the
tangential class.

Bogosel \cite{Bog} certified strict local maximality of $R_n$ for
$5\le n\le25$ by computing the shape Hessian with rigorous error bounds.
Bogosel, Bucur and Fragal\`{a} \cite{BBFlocal} gave an analytic proof for
all $n\ge5$ and subsequently proved the global bound
$\Tor(P)\le\Tor(R_n)$ for simple polygons of prescribed area with at
most $n$ sides, with equality only for $R_n$ up to congruence
\cite[Theorem~1]{BBF}. The proof in \cite{BBF} uses an area--angle
partition inspired by the triangular covering of Solynin and Zalgaller
\cite{SZ} for logarithmic capacity. It compares the mixed torsional
rigidity of each cell with that of an isosceles triangle. Gui, Hu,
Huang, Li and Yang \cite{GHHLY} proved that a convex polygon is
stationary for $\Tor$ under area-preserving variations of its vertices
if and only if it is regular.

For Robin boundary conditions with a fixed positive parameter, Gui,
Hu, Li and Yang \cite{GHLY} obtained a quantitative bound for tangential
polygons. Chen, Cheng and Yang \cite{CCY} proved that $R_n$ uniquely
maximizes Robin torsional rigidity up to congruence among simple
polygons of the same area with at most $n$ sides.

Wang \cite[Theorem~1.1]{Wang} proved the global Dirichlet result as
part of a comparison for the family of Sobolev quotients
\[
  \inf_{0\ne v\in H^1_0(P)}
  \frac{\int_P|\nabla v|^2}{{(\int_P|v|^p)}^{2/p}},
  \qquad 1\le p\le2.
\]
The endpoints give $1/\Tor(P)$ and the first Dirichlet eigenvalue.
For the eigenvalue, Li \cite[Theorem~1.1]{Li} obtained a sharp
correction proportional to $n-k$ for a polygon with $k\le n$ sides.
Wang \cite[Theorem~15.1 and Corollary~15.3]{Wang} obtained quantitative
bounds in terms of the number of convex vertices. In \thmref{th:gap}
we impose this latter constraint on the maximum problem, allowing
arbitrarily many reflex vertices.

The choice of starting point distinguishes $\Tor(P)$ from $M(P)$.
By \eqref{eq:exit},
\[
  \frac{2\Tor(P)}{|P|}=\frac{1}{|P|}\int_P\E_a\tau_P\,da,\qquad
  2M(P)=\max_{a\in P}\E_a\tau_P.
\]
Henrot, Lucardesi and Philippin \cite{HLP} studied the mean-to-max
ratio $\Tor(P)/(|P|M(P))$ and the product of $M(P)$ with the first
Dirichlet eigenvalue. For convex planar domains, Deng \cite{Deng}
proved the sharp lower bound $1/3$ for this ratio. See also Zhang and
Zhou \cite[eq.~(1.2)]{ZZ} for the higher-dimensional bounds and Amato,
Della Pietra, Gavitone and Sannipoli \cite[Theorem~1.1]{ADGS} for a
quantitative refinement. Even for convex $P$, combining the planar
bound with the polygonal Saint-Venant inequality gives only
$M(P)\le 3\Tor(R_n)/|R_n|$. This bound is strict on $R_n$ itself.
To obtain the sharp constant we keep the starting point $a$ arbitrary.

\subsection{Idea of the proof}\label{sub:idea}
A conformal map $f$ from the unit disk onto $P$ with $f(0)=a$ encodes
$4u_P(a)$ and $|P|/\pi$ as two quadratic forms in its Taylor coefficients.
The first identity is the exit time formula of Ba\~{n}uelos and Carroll
\cite[Lemma~1.1]{BC}, for which Markowsky \cite[Lemma~1]{Markowsky} gave
a martingale proof. The second is the area formula. Solynin \cite{Solynin}
proved that among $n$-gons of prescribed area the regular polygon based
at its center maximizes the conformal radius $|f'(0)|$. In the exit time
problem the higher coefficients also enter the quantity to be maximized.

The Schwarz--Christoffel formula expresses $\log f'$ in terms of the
signed turns of the boundary. When $\ell(P)<n$, a circular-mean
inequality of Wang \cite[Lemma~16.3]{Wang} counts just the positive
turns. Integrating it with a suitable weight gives the gap in
\thmref{th:gap}. For $n\ge5$, Dong, Yang, Pan, Xu and Cui
\cite[Corollary~9.2]{Dong} obtained a gap of order $n^{-4}$ for the
first positive Neumann eigenvalue under the same vertex constraint.
For polygons with at most $n$ sides, Wang \cite[Theorem~1.1]{WangSW}
showed that the area-normalized Neumann deficit controls the square of
the relative symmetric difference from $R_n$, minimized over rigid
motions.

Now let $P$ be a convex $n$-gon with $n\ge5$. Write $h$ and $h_*$ for
the derivatives of the maps onto $P$ and $R_n$ based at $a$ and $o$,
respectively, each divided by its value at the origin. Let $D(x)$ be the
circular mean of $|h|^2-|h_*|^2$ at radius $\sqrt{x}$. The area formula
integrates the squared modulus against $dx$, whereas evaluation of the
torsion function at the base point introduces the weight $-\log x$.
As we show in \eqref{eq:deficit}, the bound $\R(P,a)\le\gamma_n$ is
therefore equivalent to
\[
  \int_0^1(\gamma_n+\log x)D(x)\,dx\ge0.
\]
The weight changes sign at $x=e^{-\gamma_n}$. To see the effect of the
negative part, let $m_1$ be the first Fourier moment of the normalized
turns as in \secref{sec:coordinates}. By \eqref{eq:sc},
$h(z)=1+2m_1z+O(z^2)$ and $h_*(z)=1+O(z^n)$. Orthogonality gives
$D(x)=4|m_1|^2x+O(x^2)$. Thus when $m_1\ne0$ the integrand is strictly
negative near zero. Even a proof that $D\ge0$ on the whole interval
would leave us with the task of comparing the two contributions.

The logarithm of $h$ depends linearly on the Fourier moments of the turns.
This suggests first comparing the mean squares of $\log|h|$ and
$\log|h_*|$. In their study of the first Dirichlet eigenvalue of convex
polygons with many sides, Cheng, Gui, Hu and Li
\cite[Lemma~4.2 and Theorem~4.3]{CGHL} proved a sharp Poisson kernel
inequality for positive atomic measures. Applied to the turns and
integrated twice, their inequality shows that $\log|h|$ has at least as
large a mean square as $\log|h_*|$ on each circle centered at zero. The
change of sign in the weight calls for more information. A finite Poisson
kernel identity allows us to estimate the outer integral from below and
the inner integral from above in terms of the same $n-1$ moments
(Lemmas~\ref{lem:poisson} and~\ref{lem:radial}).

To pass from logarithms to squared moduli, we use the freedom to
rearrange the values of $\log|h_*|^2$ on each circle. At radius $r$,
after a rotation, these values are given by
$-(4/n)\log|1-r^n\zeta^n|$, $|\zeta|=1$. We replace $\zeta^n$ by
$B(\zeta)$, where
\[
  B(z)=\frac{H(z)}{1+H(z)},\qquad H(z)=\frac{zh'(z)}{2h(z)}.
\]
As shown in \secref{sec:means}, $B$ extends across the prevertices of
$P$ with value one and preserves normalized arclength on the unit circle.
Thus the rearrangement preserves the distribution of the comparison
function and places its peaks in the directions of those prevertices.
The choice matters when we linearize the exponential. Writing
$U=\log|h(r\zeta)|^2$ and denoting the rearranged function by $V$, we
can now bound the circular mean of $e^V(U-V)$ from below by a positive
multiple of the mean of $V(U-V)$ (\lemref{lem:linear}). Together with
the quadratic remainder, this gives the lower bound for $D$. Averaging
$U$ over the $n$ rotations of the regular polygon gives the complementary
upper bound at small radii. Combining these estimates, we find that near
equality the deficit controls a weighted sum of squares of the first
$n-1$ moments (\propref{prop:convex}). When all these moments vanish, the
turns are equal and the prevertices are equally spaced. This forces $P$
to be regular and $a$ to be its center.

\section{Conformal coordinates and the regular polygon}\label{sec:coordinates}

Write $\D$ for the unit disk, $\T=\partial\D$, and $\av{\cdot}$
for integration against normalized arclength on $\T$. Fix any $a\in P$.
Let $f\colon\D\to P$ be a Riemann map with $f(0)=a$ and put $\lambda=|f'(0)|$.
Divide $f-a$ by $f'(0)$ and denote the resulting map by $g$. Write
\[
  h(z)=g'(z)=1+\sum_{k\ge1}h_kz^k,\qquad
  A=1+\sum_{k\ge1}\frac{|h_k|^2}{k+1},\qquad
  C=1+\sum_{k\ge1}\frac{|h_k|^2}{(k+1)^2}.
\]
Integrating $|f'|^2$ over $\D$ gives $|P|=\pi\lambda^2 A$. Since
$\Delta|f-a|^2=4|f'|^2$, the function $4u_P\circ f+|f-a|^2$ is harmonic.
By Carath\'{e}odory's theorem it has boundary values $\lambda^2|g|^2$.
The mean value property and Parseval's identity give
$4u_P(a)=\lambda^2\av{|g|^2}=\lambda^2 C$. Thus
\begin{equation}\label{eq:ratio}
  \R(P,a)=\frac{C}{A},\qquad C\le 1+\frac{A-1}{2}.
\end{equation}
The inequality uses $1/(k+1)\le1/2$ for $k\ge1$. In particular, the
conformal radius has canceled from the ratio.

Let $\xi_i\in\T$ be the preimage under $f$ of the $i$th vertex of $P$,
whose interior angle is $\theta_i$. Define the normalized turns $p_i$,
the associated measure $\mu$ and its Fourier coefficients by
\[
  p_i=\frac{\pi-\theta_i}{2\pi},\qquad
  \mu=\sum_i p_i\delta_{\xi_i},\qquad
  m_k=\widehat\mu(k)=\int_\T\bar\xi^{\,k}\,d\mu(\xi)
     =\sum_i p_i\bar\xi_i^{\,k}\quad(k\ge1).
\]
The signed measure $\mu$ has total mass $\sum_i p_i=1$. Exactly
$\ell(P)$ of the weights are positive, so $\mu$ is a probability measure
when $P$ is convex. The moduli $|m_k|$ are independent of the rotation of
the disk parameter. The disk form of the Schwarz--Christoffel formula
\cite[\S4.1]{DT} gives
\begin{equation}\label{eq:sc}
  h(z)=\prod_i(1-\bar\xi_i z)^{-2p_i},\qquad
  \log h(z)=2\sum_{k\ge1}\frac{m_k}{k}z^k,
\end{equation}
where $\log h(0)=0$. Logarithmic differentiation yields
\begin{equation}\label{eq:H}
  H(z):=\frac{zh'(z)}{2h(z)}
  =\sum_{k\ge1}m_kz^k=\sum_i\frac{p_i}{1-\bar\xi_i z}-1.
\end{equation}

For the regular $n$-gon based at its center, rotational symmetry and
uniqueness of the normalized map force equally spaced prevertices.
Taking one of them at $1$ gives
\[
  h_*(z)=(1-z^n)^{-2/n}=\sum_{j\ge0}c_jz^{nj},\qquad
  c_0=1,\qquad c_j=\frac{(2/n)(2/n+1)\cdots(2/n+j-1)}{j!}.
\]
Consequently
\begin{equation}\label{eq:regular}
  \gamma_n=\frac{C_n}{A_n},\qquad
  C_n=\sum_{j\ge0}\frac{c_j^2}{(nj+1)^2},\qquad
  A_n=\sum_{j\ge0}\frac{c_j^2}{nj+1}.
\end{equation}
This computes the value at the center without assuming that it is
maximal. For the equivalent hypergeometric expression for the exit time
at the center, see \cite[Example~6]{Markowsky} and \cite[Eq.~(1.1)]{Coffey}.

\begin{lemma}\label{lem:gamma}
For each integer $n\ge4$, let $R_n$ be a regular $n$-gon with center $o$
and let $u_{R_n}$ solve $-\Delta u_{R_n}=1$ in $R_n$ with zero
Dirichlet data. Write $\gamma_n=4\pi u_{R_n}(o)/|R_n|$ and let $\zeta$
denote the Riemann zeta function. For $n\ge5$ we have
$1-\gamma_n<4\zeta(3)n^{-3}$, and $1-\gamma_4<5/64$. As $n\to\infty$,
\begin{equation}\label{eq:asymptotics}
  1-\gamma_n=\frac{4\zeta(3)}{n^3}-\frac{4\zeta(4)}{n^4}+O(n^{-5}),
  \qquad \gamma_n-\gamma_{n-1}=\frac{12\zeta(3)}{n^4}+O(n^{-5}).
\end{equation}
\end{lemma}

\begin{proof}
Set $t=1/n$. The normalized circumradius is
$\int_0^1 h_*(x)\,dx=t\,\mathrm{B}(t,1-2t)$. Multiplying its square
by $\sin(2\pi t)/(2\pi t)$ gives the area divided by $\pi$. Euler's
reflection formula thus yields
\[
  A_n=\frac{\Gamma(1+t)^2\Gamma(1-2t)}{\Gamma(1-t)^2\Gamma(1+2t)}.
\]
In the expansion
$\log\Gamma(1+z)=-\gamma_{\mathrm E}z+\sum_{j\ge2}(-1)^j\zeta(j)z^j/j$
for $|z|<1$, the linear and even powers cancel in $\log A_n$. Hence
\begin{equation}\label{eq:logarea}
  \log A_n=\sum_{\substack{j\ge3\\ j\ \mathrm{odd}}}
  \frac{2(2^j-2)}{j}\zeta(j)t^j
  \le4\zeta(3)t^3+\frac{12\zeta(5)t^5}{1-4t^2}.
\end{equation}
Indeed, from $j=5$ onwards the ratio of successive coefficients is at
most four. We use $\zeta(3)<1.21$ and $\zeta(5)<1.04$, both obtained by
summing six terms and bounding the tail by an integral.

For $t\le1/5$ the last term in \eqref{eq:logarea} is less than $3t^4$.
The first two nonconstant terms of $C_n$ compensate for it, since
\[
  C_n\ge1+t^4\left[\frac{4}{(1+t)^2}
          +\left(\frac{1+2t}{2+t}\right)^2\right]
      \ge1+\frac{109}{36}t^4>e^{3t^4}.
\]
The last inequality follows from $e^v\le(1-v)^{-1}$ for $0\le v<1$.
It follows that $1-\gamma_n\le\log A_n-\log C_n<4\zeta(3)t^3$.
For $t=1/4$ the same estimates give $\log A_4<0.092$ and
$C_4\ge1+1/100+1/576$. Using the cubic Taylor lower bound for
$e^{-0.092}$ gives $\gamma_4>59/64$.

Finally, writing $Q_j(t)=\prod_{i=1}^{j-1}(1+2t/i)$ gives
\[
  C_n=1+4t^4\sum_{j\ge1}\frac{Q_j(t)^2}{j^2(j+t)^2}
     =1+4\zeta(4)t^4+O(t^5).
\]
Indeed, $Q_j(t)\le e^{2/5}j^{2/5}$ and
$Q_j'(t)\le2(1+\log j)Q_j(t)$ on $[0,1/5]$, so the differentiated
series converges uniformly. Combining this with \eqref{eq:logarea}
gives the first expansion in \eqref{eq:asymptotics}. Subtraction
gives the second.
\end{proof}

\section{Counting the strictly convex vertices}\label{sec:count}

For signed turns the relevant count comes from the zeros of $H-b$. We
recall Wang's estimate \cite[Lemma~16.3]{Wang}, using the polynomial
argument of \cite[Lemma~2.2]{Dong}. We include it to explain why adding
reflex vertices does not weaken the bound.

\begin{lemma}\label{lem:signed}
Let $\xi_1,\ldots,\xi_N$ be distinct points of the unit circle
$\T=\partial\D$, and let $p_1,\ldots,p_N$ be nonzero real numbers with
$\sum_i p_i=1$. Put $\ell=\#\{i:p_i>0\}$ and define the rational function
\[
  H(z)=\sum_{i=1}^N\frac{p_i}{1-\bar\xi_i z}-1,\qquad
  z\in\mathbb C\setminus\{\xi_1,\ldots,\xi_N\}.
\]
Let $\av{\cdot}$ denote the average over $\zeta\in\T$ with
respect to arclength. For every holomorphic function $\varphi$ on the
unit disk $\D$ with $\varphi(0)=1$, every $b\ge0$ and every $0<r<1$,
we have
\begin{equation}\label{eq:signed}
  \av{|\varphi(r\zeta)(H(r\zeta)-b)|^2}\ge(1+b)^2r^{2\ell}.
\end{equation}
\end{lemma}

\begin{proof}
Clear denominators by writing $Q(z)=\prod_i(1-\bar\xi_i z)$ and
$N_b=Q(H-b)$. Since $H(\infty)=-1$, the leading coefficient of $N_b$
has modulus $1+b$. No zero lies on $\T$. Indeed $N_b(\xi_i)\ne0$, and
$\re H=-1/2$ elsewhere on $\T$. As $b\to\infty$, $N_b/b\to-Q$
coefficientwise. Near each simple zero $\xi_i$ of $Q$, solving
$b=p_i/(1-\bar\xi_i z)+O(1)$ gives a zero
$\xi_i(1-p_i/b+O(b^{-2}))$. Thus exactly $\ell$ zeros are inside $\D$,
and continuity preserves this count for every $b\ge0$. Each such zero
contributes at least $\log r$ to $\av{\log|N_b(r\zeta)|}$, since
$\av{\log|r\zeta-w|}=\log\max\{r,|w|\}$. Exterior zeros contribute
nonnegative terms. Now $\av{\log|Q(r\zeta)|}=0$ and Jensen's formula
gives $\av{\log|\varphi(r\zeta)|}\ge0$. The arithmetic--geometric mean
inequality proves \eqref{eq:signed}, with radii passing through zeros
included by continuity.
\end{proof}

\pagebreak[3]
\begin{proposition}\label{prop:fewer}
Let $n\ge4$ be an integer and let $P$ be a simple planar polygon with
$\ell(P)<n$, where $\ell(P)$ counts the vertices with interior angle
less than $\pi$. Let $R_n$ be a regular $n$-gon of area $|P|$ with
center $o$. For $Q=P,R_n$, let $u_Q$ solve $-\Delta u_Q=1$ in $Q$
with zero Dirichlet data. Then
\[
  \R(P):=\frac{4\pi}{|P|}\max_P u_P
    <\gamma_n:=\frac{4\pi}{|R_n|}u_{R_n}(o).
\]
If $n\ge5$, then $\gamma_n-\R(P)\ge n^{-4}$.
\end{proposition}

\begin{proof}
Set $m=n-1$ and use any base point $a$. Taking $\varphi=h$ and
$r^2=e^{-t}$ in \eqref{eq:signed} turns $hH$ into $zh'/2$. Parseval's
identity, with the constant term removed, gives
\[
  \sum_{k\ge1}(k-2b)^2|h_k|^2e^{-kt}
  \ge4\bigl((1+b)^2e^{-mt}-b^2\bigr).
\]
The right side is largest at $b=b(t)=(e^{mt}-1)^{-1}$, where it equals
$4b(t)$. The factor $k^2$ on the left calls for a weight whose Laplace
transform decays like $k^{-3}$ to recover the area weights in
\eqref{eq:ratio}. Integrating against $t^2e^{-t}\,dt/2$ and expanding
$b(t)=\sum_{j\ge1}e^{-mjt}$ gives, by Tonelli's theorem,
\begin{equation}\label{eq:Ik}
  \sum_{k\ge1}I_k|h_k|^2\ge4\sum_{j\ge1}\frac{1}{(mj+1)^3},\qquad
  I_k=\frac12\int_0^\infty t^2e^{-Kt}(k-2b(t))^2\,dt,\quad K=k+1.
\end{equation}

We claim that $KI_k\le\gamma_n-1/K$. The elementary inequalities
$2\sinh(v/2)\ge v$ and $\coth(v/2)\ge2/v$ yield
\[
  b(t)^2\le\frac{e^{-mt}}{m^2t^2},\qquad
  b(t)\ge\frac{1}{mt}-\frac12.
\]
In the expansion
\[
  KI_k=\frac{k^2}{K^2}-2kK\int_0^\infty t^2e^{-Kt}b(t)\,dt
    +2K\int_0^\infty t^2e^{-Kt}b(t)^2\,dt,
\]
the first integral is at least $\max\{0,1/(mK^2)-1/K^3\}$, and the
second is at most $1/[m^2(K+m)]$. Consequently
\begin{equation}\label{eq:Ikbound}
  1-\frac1K-KI_k\ge
  \left(1-\frac1K\right)\max\left\{\frac1K,\frac2m-\frac1K\right\}
    -\frac{2K}{m^2(K+m)}.
\end{equation}
The right side attains its minimum at $K=m$. It decreases for
$2\le K\le m$ since $(K-1)/K^2$ decreases there. For $K\ge m$ the
derivative of the product is at least $(1-1/m)/K^2$, whereas the term
subtracted has derivative $2/[m(K+m)^2]$. As $m\ge3$, the minimum is
$(m-2)/m^2>5/(m+1)^3$. \lemref{lem:gamma} proves the claim.

By \eqref{eq:ratio} and \eqref{eq:Ik},
\begin{equation}\label{eq:fewer}
  A\bigl(\gamma_n-\R(P,a)\bigr)
  =\sum_{k\ge1}\left(\gamma_n-\frac{1}{k+1}\right)
            \frac{|h_k|^2}{k+1}-(1-\gamma_n)
  \ge4\sum_{j\ge1}\frac{1}{(mj+1)^3}-(1-\gamma_n).
\end{equation}
For $n=4$ the first four terms, including the factor $4$, already
exceed $5/64$. For $n\ge5$ compare $mj+1=nj-(j-1)$ with $nj$.
The tangent inequality $(1-v)^{-3}\ge1+3v$ for $0\le v<1$ and
\lemref{lem:gamma} give
\[
  A\bigl(\gamma_n-\R(P,a)\bigr)>\frac{12}{n^4}\sum_{j\ge2}\frac{j-1}{j^4}
         >\frac{9}{8n^4},
\]
where $j=2,3,4$ suffice for the last inequality. This proves the desired
bound if $A\le9/8$. Otherwise \eqref{eq:ratio} gives $\R(P,a)<17/18$,
while $\gamma_n>24/25$. Taking a maximizing point proves the proposition.
\end{proof}

\section{The moment comparison for convex polygons}\label{sec:moments}

In this section and the next, $P$ is a convex $n$-gon with $n\ge5$ and
$a\in P$ is fixed but arbitrary. Thus $p_i>0$ and the measure
$\mu=\sum_i p_i\delta_{\xi_i}$ associated with the map based at $a$ is
a probability measure. \lemref{lem:gamma} gives
$\gamma_n>1-5/n^3\ge24/25$, which motivates the choice of $\beta$ below.

\begin{proposition}\label{prop:convex}
Let $P$ be a convex $n$-gon, $n\ge5$, and fix $a\in P$. Let $f$ map the
unit disk conformally onto $P$ with $f(0)=a$. For each vertex let
$\theta_i$ be its interior angle and $\xi_i$ its preimage on the unit
circle under $f$. Define
\[
  m_k=\sum_{i=1}^n\frac{\pi-\theta_i}{2\pi}\bar\xi_i^{\,k},
  \qquad \beta=\frac{24}{25},\quad q=e^{-\beta},\quad
  \omega_k=\frac{q^{k+1}}{k^2(k+1)^2}\quad(k\ge1).
\]
Let $R_n$ be a regular $n$-gon of area $|P|$ with center $o$. For
$Q=P,R_n$, let $u_Q$ solve $-\Delta u_Q=1$ in $Q$ with zero Dirichlet
data. Set $\R(P,a)=4\pi u_P(a)/|P|$ and
$\gamma_n=4\pi u_{R_n}(o)/|R_n|$. Then
\begin{equation}\label{eq:convex}
  \gamma_n-\R(P,a)\ge
    \min\left\{\frac{1}{8n^3},\ \frac14\sum_{k=1}^{n-1}\omega_k|m_k|^2\right\}.
\end{equation}
\end{proposition}

To see which moments matter, put $r=\sqrt x$ for $0<x<1$ and define
\[
  D(x)=\av{|h(r\zeta)|^2}-\av{|h_*(r\zeta)|^2}.
\]
Integrating $x^k$ against $1$ and $-\log x$ gives $(k+1)^{-1}$ and
$(k+1)^{-2}$, respectively. Thus \eqref{eq:ratio} and
\eqref{eq:regular} give the identity
\begin{equation}\label{eq:deficit}
  A\bigl(\gamma_n-\R(P,a)\bigr)=\int_0^1(\gamma_n+\log x)D(x)\,dx.
\end{equation}
All integrals converge absolutely by the area formula. Our aim is to
bound $D$ from below where the weight is positive and from above where
it is negative.

The Fourier expansion of $\log h$ suggests two quadratic expressions,
\begin{equation}\label{eq:ST}
  S(x)=\sum_{k\ge1}\big(|m_k|^2-\mathbf1_{n\mid k}\big)\frac{x^k}{k^2},
  \qquad T(x)=\sum_{\substack{k\ge1\\ n\nmid k}}|m_k|^2\frac{x^k}{k^2}.
\end{equation}
Up to a constant, $S$ compares the mean squares of $\log|h|$ and
$\log|h_*|$, while $T$ retains the frequencies absent from $\log|h_*|$.
\secref{sec:means} relates both to $D$.

\subsection{A finite Poisson kernel identity}\label{sub:poisson}
For $0<t<1$ let $P_t(\eta)=(1-t^2)/|1-t\eta|^2$ on $|\eta|=1$. The
Poisson moment inequality \cite[Theorem~4.3]{CGHL} gives $G(t)\ge0$ in
the notation below. We use the Fej\'{e}r kernel argument
of \cite[Lemma~4.2]{CGHL} to obtain two-sided bounds that include the
moment of order $n-1$.

\begin{lemma}\label{lem:poisson}
Let $n\ge5$ be an integer and let $\mu=\sum_i p_i\delta_{\xi_i}$ be a
probability measure on at most $n$ distinct points of the unit circle.
Set $m_k=\sum_i p_i\bar\xi_i^{\,k}$ for $k\ge1$. For $0<t<1$ and
integers $d\ge1$ put
\[
  G(t)=\sum_{k\ge1}|m_k|^2t^k-\frac{t^n}{1-t^n},\qquad
  N_d(t)=1-t^{2d}-4d\,\frac{1-t}{1+t}\,t^d.
\]
Then
\begin{align}
  \sum_{k=1}^{n-1}N_{n-k}(t)t^k|m_k|^2
    &\le(1-t^n)^2G(t)\le\sum_{k=1}^{n-1}t^k|m_k|^2,
    \label{eq:poisson}\\
  1-|m_{jn}|^2&\le4j^2\sum_{k=1}^{n-1}(n-k)|m_k|^2\qquad(j\ge1).
    \label{eq:multiples}
\end{align}
Moreover $N_d(t)$ increases with $d$ and $N_1(t)=(1-t)^3/(1+t)$.
\end{lemma}

\begin{proof}
Take independent $Z,Z'$ with law $\mu$, and write
$Z\overline{Z'}=e^{i\Theta}$. Then $\E\cos(k\Theta)=|m_k|^2$.
Multiplying the Poisson kernel by $|1-t^ne^{in\theta}|^2$ truncates
its Fourier series, since
\[
  |1-t^ne^{in\theta}|^2P_t(e^{i\theta})
  =(1-t^2)\left|\sum_{j=0}^{n-1}t^je^{ij\theta}\right|^2.
\]
Taking expectations and separating the constant terms gives
\begin{equation}\label{eq:truncation}
  (1-t^n)^2G(t)=\sum_{k=1}^{n-1}(t^k-t^{2n-k})|m_k|^2
       -t^n\E\bigl[(1-\cos n\Theta)P_t(e^{i\Theta})\bigr].
\end{equation}
To bound the error, let $F_n(\theta)=|\sum_{j=0}^{n-1}e^{ij\theta}|^2$.
The event $Z=Z'$ has probability $\sum_i p_i^2\ge1/n$ and on this
event $F_n=n^2$. Hence
\[
  \E\bigl[\mathbf1_{Z\ne Z'}F_n(\Theta)\bigr]\le\E F_n(\Theta)-n
    =2\sum_{k=1}^{n-1}(n-k)|m_k|^2.
\]
Now $1-\cos n\theta=(1-\cos\theta)F_n(\theta)$ and
$(1-\cos\theta)P_t(e^{i\theta})\le2(1-t)/(1+t)$. Substitution in
\eqref{eq:truncation} proves \eqref{eq:poisson}. The same argument
without $P_t$, using $1-\cos(jv)\le j^2(1-\cos v)$, proves
\eqref{eq:multiples}.

Finally,
\[
  \frac{(1+t)(N_{d+1}(t)-N_d(t))}{t^d(1-t)}
    =(1+t)^2t^d-4t+4d(1-t)>0
\]
by $t^d\ge1-d(1-t)$. The formula for $N_1$ follows by factoring.
\end{proof}

\subsection{The two radial integrals}\label{sub:integrals}
The functions $S$ and $T$ in \eqref{eq:ST} are obtained by integrating
power series twice with respect to $dt/t$. In particular,
\begin{equation}\label{eq:Sint}
  S(x)=\int_0^x G(t)\log(x/t)\,\frac{dt}{t}\ge0.
\end{equation}
In the following comparison the factor four will absorb the constants
lost in passing from logarithms to squared moduli.

\begin{lemma}\label{lem:radial}
Let $n\ge5$ be an integer and let $\mu$ be a probability measure
supported on at most $n$ points of the unit circle $\T$. For $k\ge1$
write $m_k=\int_\T\bar\xi^{\,k}\,d\mu(\xi)$. For $0<x<1$ set
\[
  S(x)=\sum_{k\ge1}\big(|m_k|^2-\mathbf1_{n\mid k}\big)\frac{x^k}{k^2},
  \qquad T(x)=\sum_{\substack{k\ge1\\ n\nmid k}}|m_k|^2\frac{x^k}{k^2}.
\]
With $q=e^{-24/25}$ and $\omega_k=q^{k+1}/[k^2(k+1)^2]$, we have
\begin{equation}\label{eq:radial}
  \int_q^1\log(x/q)S(x)\,dx\ge4\int_0^q\log(q/x)T(x)\,dx
   \ge4\sum_{k=1}^{n-1}\omega_k|m_k|^2.
\end{equation}
\end{lemma}

\begin{proof}
We compare the coefficients of $|m_k|^2$ in a lower bound for the outer
integral and an upper bound for the inner one, using
\[
  \omega_k=\int_0^q\log(q/x)\frac{x^k}{k^2}\,dx
\]
as the unit for each coefficient. This identity also proves the second
inequality in \eqref{eq:radial} by retaining the first $n-1$ terms of $T$.
We use $q<0.39$, which follows from the first five terms of the series
for $e^\beta$.

For the outer integral, apply \eqref{eq:poisson} to \eqref{eq:Sint},
drop the factor $(1-t^n)^{-2}\ge1$ and put $t=xu$. For
$2\le k\le n-1$, $N_{n-k}(xu)\ge N_1(xu)\ge(1-u)^4$. The first moment
needs a better estimate because $x$ decays most slowly near zero.
Here $n-1\ge4$ gives
\[
  N_{n-1}(xu)\ge N_4(xu)\ge1-4u^3,
\]
since $16v(1-v)/(1+v)\le3$ for $0\le v\le1$. Integrating gives
\[
  S(x)\ge\sum_{k=1}^{n-1}b_kx^k|m_k|^2,\qquad
  b_1=\int_0^1(1-4u^3)\log(1/u)\,du=\frac34.
\]
For $k\ge2$, differentiation of the beta integral gives
\[
  b_k=\int_0^1 u^{k-1}(1-u)^4\log(1/u)\,du
   =\frac{24\sum_{i=0}^4(k+i)^{-1}}{k(k+1)(k+2)(k+3)(k+4)}.
\]
Since
\[
  \int_q^1\log(x/q)x^k\,dx=\frac{\beta(k+1)-1+q^{k+1}}{(k+1)^2},
\]
the coefficient of $|m_k|^2$ relative to $\omega_k$ is at least
$k^2b_k[\beta(k+1)-1]/q^{k+1}$. For $k=1,2,3$ this exceeds
$4.5,6,11$, respectively, using $b_2=29/600$ and $b_3=51/4900$. The
lower bound increases for $k\ge3$. Indeed, comparing summands in the
formula for $b_k$ gives $b_{k+1}/b_k\ge k^2/[(k+5)(k+1)]$, and
$(k+1)/(k+5)>q$ there.

For the inner integral, \eqref{eq:poisson} and \eqref{eq:multiples}
give, for $0<t\le q$,
\begin{align*}
  \sum_{\substack{k\ge1\\ n\nmid k}}|m_k|^2t^k
    &=G(t)+\sum_{j\ge1}(1-|m_{jn}|^2)t^{jn}\\
    &\le\sum_{k=1}^{n-1}\left[
        \frac{t^k}{(1-t^n)^2}+
        \frac{4(1+t^n)(n-k)t^n}{(1-t^n)^3}\right]|m_k|^2\\
    &\le\sum_{k=1}^{n-1}\big[1.03t^k+4.2(n-k)t^n\big]|m_k|^2,
\end{align*}
since $t^n<0.39^5$. The integration in \eqref{eq:Sint} sends $t^k$
to $x^k/k^2$, and integrating this against $\log(q/x)$ on $(0,q)$ gives
$\omega_k$. Thus the coefficient relative to $\omega_k$ is at most
\[
  1.03+4.2(n-k)q^{n-k}\left(\frac{k(k+1)}{n(n+1)}\right)^2.
\]
Here $dq^d\le q$ for integers $d\ge1$, and $k(k+1)/[n(n+1)]\le1/5$
for $k=1,2$. Thus the relative coefficient is at most $1.1$ for $k=1,2$
and $2.7$ for $k\ge3$. Since $4.5>4(1.1)$ and $11>4(2.7)$, the first
inequality in \eqref{eq:radial} follows.
\end{proof}

\section{From logarithmic moments to circular means}\label{sec:means}

We now prove \propref{prop:convex}. If $\R(P,a)<1-5/n^3$,
\lemref{lem:gamma} gives \eqref{eq:convex} since $5-4\zeta(3)>1/8$.
We may therefore suppose
\begin{equation}\label{eq:near}
  \R(P,a)\ge1-5/n^3\ge\beta.
\end{equation}
By \eqref{eq:ratio}, $A\le25/23$. For later use we record the bounds
\begin{equation}\label{eq:bounds}
  |h(z)|^2\ge\frac16\quad(z\in\D),\qquad
  |h(z)|^2\le2\quad(|z|^2\le q).
\end{equation}
Indeed $h_1=2m_1$ gives $|m_1|\le1/\sqrt{23}$. The weighted
arithmetic--geometric mean inequality in \eqref{eq:sc} gives
\[
  |h(z)|^2\ge\left(\sum_i p_i|1-\bar\xi_i z|^2\right)^{-2}
    \ge(2+2/\sqrt{23})^{-2}>\frac16.
\]
For $|z|^2\le q$, Cauchy--Schwarz gives
$|h(z)-1|^2\le(A-1)((1-q)^{-2}-1)<(\sqrt2-1)^2$.

\subsection{Choosing the comparison function}\label{sub:comparison}
For $r=\sqrt x$ write
\[
  U(\zeta)=\log|h(r\zeta)|^2=4\re\sum_{k\ge1}\frac{m_kr^k\zeta^k}{k}.
\]
We need a function $V$ with the distribution of $\log|h_*(r\zeta)|^2$.
This leaves freedom to arrange its values on $\T$. We choose the
arrangement so that the large values of $V$ occur at the prevertices
of $P$. Indeed \eqref{eq:H} gives
\[
  1+2\re H(z)=\sum_i p_i\frac{1-|z|^2}{|1-\bar\xi_i z|^2}>0
       \qquad(z\in\D).
\]
The Cayley transform of $1+2H$ maps $\D$ into itself and is given by
\[
  B(z)=\frac{H(z)}{1+H(z)}.
\]
The poles of $H$ are removable for $B$, with $B(\xi_i)=1$. Elsewhere
on $\T$ we have $\re H=-1/2$, so $|B|=1$ there. Since $B(0)=0$, the
map $B$ preserves normalized arclength on $\T$. Indeed $\av{B^j}=0$
for $j\ge1$, and trigonometric polynomials are dense in $C(\T)$.
With $s=r^n$ and $\alpha=2/n$, take
\[
  V(\zeta)=-2\alpha\log|1-sB(\zeta)|,\qquad W=U-V.
\]
Then $U,V$ have mean zero. Arclength invariance and Parseval's identity give
\begin{equation}\label{eq:UV}
  D(x)=\av{e^U-e^V},\qquad 8S(x)=\av{U^2-V^2}.
\end{equation}

Taylor's formula for the exponential controls $\av{W^2}$. To recover
$\av{U^2-V^2}$ we also need the mixed term $2\av{VW}$. We will show that
the linear term $\av{e^VW}$ controls it. Both $V$ and $e^V$ admit
integral representations in terms of $P_b(B)$, so we first study the
dependence on $b$ of $\av{P_b(B)W}$. Since $\av{W}=0$, this quantity
is $O(b)$ at zero. The weight $w$ in the next lemma measures the
possible decay of the remaining factor as $b$ approaches one.

\begin{lemma}\label{lem:monotone}
Let $P$ be a convex $n$-gon, $n\ge5$, and let $u_P$ solve $-\Delta u_P=1$
in $P$ with zero Dirichlet data. Fix $a\in P$ such that
$4\pi u_P(a)/|P|\ge1-5/n^3$. Let $f$ map the unit disk conformally onto
$P$ with $f(0)=a$ and set $h=f'/f'(0)$. For $0<r<1$ put
$s=r^n$, $\alpha=2/n$ and
\[
  H(z)=\frac{zh'(z)}{2h(z)},\qquad B(z)=\frac{H(z)}{1+H(z)}.
\]
On the unit circle $\T$ define
\[
  U(\zeta)=\log|h(r\zeta)|^2,\qquad
  V(\zeta)=-2\alpha\log|1-sB(\zeta)|,\qquad W=U-V,
\]
where $B$ is extended by continuity. Let $\av{\cdot}$
denote the normalized arclength average on $\T$. For $0<b<1$ set
\[
  P_b(\eta)=\frac{1-b^2}{|1-b\eta|^2}\quad(\eta\in\T),\qquad
  F(b)=\frac1b\av{P_b(B)W},\qquad
  w(b)=\frac{1-b}{(1+b)^3}.
\]
Then $F\ge0$ and $F/w$ is nondecreasing on $(0,1)$.
\end{lemma}

\begin{proof}
Since $U=4\int_0^r\re H(t\zeta)\,dt/t$ and
$2\re H(t\zeta)=\sum_i p_iP_t(\bar\xi_i\zeta)-1$, the Poisson formula
for the harmonic function $\re[(1+bB)/(1-bB)]$ yields
\[
  \av{P_b(B)U}=4\int_0^r\sum_i p_i\re
        \frac{bB(t\xi_i)}{1-bB(t\xi_i)}\,\frac{dt}{t}.
\]
The interchange is justified by $H(t\zeta)=O(t)$ uniformly at zero.
Arclength invariance and the Poisson formula give
$\av{P_b(B)V}=-2\alpha\log(1-bs)$, the same integral with $t^n$ in
place of $B(t\xi_i)$.

Fix $t$ and write $H(t\xi_i)=X_i+\mathrm{i}Y_i$, $c=t^n/(1-t^n)$ and
$v=1-b$. Using $B=H/(1+H)$, the difference of the two integrands after
division by $b$ is
\begin{equation}\label{eq:J}
  \sum_i p_i\re\frac{X_i+\mathrm{i}Y_i}{1+v(X_i+\mathrm{i}Y_i)}
    -\frac{c}{1+vc}
   =J(b)+\sum_i p_i\frac{vY_i^2}{d_i(d_i^2+v^2Y_i^2)},
\end{equation}
where $d_i=1+vX_i>0$ and $J(b)=\sum_i p_i X_i/d_i-c/(1+vc)$.

To prove $J(b)\ge0$, form the symmetric matrix
\[
  K_{ij}=b+v\re\frac{1}{1-t\xi_i\bar\xi_j}.
\]
Its entries are positive and $Kp=d$. For any probability vector $u$,
the geometric series and $G(t)\ge0$ from \lemref{lem:poisson}, applied
with weights $u$, give
\[
  u^{\mathsf T}Ku=1+v\sum_{k\ge1}t^k
    \left|\sum_i u_i\bar\xi_i^{\,k}\right|^2\ge1+vc.
\]
The reciprocal denominators in $J$ suggest testing this inequality on
the vector $y_i=p_i/d_i$ after normalization. By symmetry,
\[
  (1+vc)\left(\sum_i y_i\right)^2\le y^{\mathsf T}Ky
    \le\frac12\sum_{i,j}K_{ij}p_i p_j(d_i^{-2}+d_j^{-2})=\sum_i y_i.
\]
Thus $\sum_i p_i/d_i\le(1+vc)^{-1}$. Since
$vJ(b)=(1+vc)^{-1}-\sum_i p_i/d_i$, we have $J(b)\ge0$. Moreover,
\[
  J'(b)=\sum_i p_i(X_i/d_i)^2-\left(\frac{c}{1+vc}\right)^2\ge0
\]
by Cauchy--Schwarz and $J(b)\ge0$.

It remains to see how fast the imaginary terms in \eqref{eq:J} can
decrease. To factor out this dependence on $b$, put
\[
  D_i=\frac{d_i}{1+b}=\frac12+\frac{1-b}{1+b}\left(X_i+\frac12\right),
  \qquad E_i=\frac{1-b}{1+b}|Y_i|.
\]
Both are nonincreasing since $X_i>-1/2$. On dividing the right side
of \eqref{eq:J} by $w(b)$ we obtain
\[
  \frac{J(b)}{w(b)}+\sum_i\frac{p_iY_i^2}{D_i(D_i^2+E_i^2)}.
\]
Each term is nonnegative and nondecreasing. Integrate against $4\,dt/t$
to conclude.
\end{proof}

\begin{lemma}\label{lem:linear}
Let $P$ be a convex $n$-gon, $n\ge5$, and let $u_P$ solve $-\Delta u_P=1$
in $P$ with zero Dirichlet data. Fix $a\in P$ such that
$4\pi u_P(a)/|P|\ge1-5/n^3$. Let $f$ map the unit disk conformally onto
$P$ with $f(0)=a$ and set $h=f'/f'(0)$. For $0<r<1$ put $s=r^n$,
$\alpha=2/n$ and
\[
  H(z)=\frac{zh'(z)}{2h(z)},\qquad B(z)=\frac{H(z)}{1+H(z)}.
\]
Extend $B$ to the unit circle by continuity and define
\[
  V(\zeta)=-2\alpha\log|1-sB(\zeta)|,\qquad
  W(\zeta)=\log|h(r\zeta)|^2-V(\zeta).
\]
With $\av{\cdot}$ denoting the normalized arclength average
over $|\zeta|=1$, we have
\[
  \av{e^VW}\ge2^{-\alpha}(1-\alpha)\av{VW},\qquad \av{VW}\ge0.
\]
\end{lemma}

\begin{proof}
For $\eta\in\T$, integration of the geometric series gives
\[
  -2\alpha\log|1-s\eta|=\alpha\int_0^1\big(P_{sy}(\eta)-1\big)\,\frac{dy}{y}.
\]
For the exponential, let
$d\nu(y)=y^{\alpha-1}(1-y)^{-\alpha}\,dy/\mathrm B(\alpha,1-\alpha)$.
The moments of $\nu$ are the coefficients $c_j$ of \eqref{eq:regular}.
Consequently
\begin{equation}\label{eq:beta}
  |1-s\eta|^{-2\alpha}=\int_0^1 P_{sy}(\eta)(1-s^2y)^{-\alpha}\,d\nu(y).
\end{equation}
Indeed, the coefficient of $\eta^j$ on both sides is
$\sum_{l\ge0}c_{l+j}c_l s^{2l+j}$ for $j\ge0$. The remaining coefficients
follow by conjugation. For fixed $s<1$ the series converge absolutely
and uniformly in $\eta$ and $y$.

Take $\eta=B(\zeta)$, multiply by $W$ and average. Since $\av{W}=0$
and $F\ge0$, the two representations give
\begin{align*}
  \av{VW}&=\alpha s\int_0^1 F(sy)\,dy\ge0,\\
  \av{e^VW}&\ge\frac{s}{\mathrm B(\alpha,1-\alpha)}
             \int_0^1\left(\frac{y}{1-y}\right)^\alpha F(sy)\,dy.
\end{align*}
Here we dropped the factor $(1-s^2y)^{-\alpha}\ge1$ in the second line.
By \lemref{lem:monotone}, $F(sy)/w(y)$ is nondecreasing, since
$w(sy)/w(y)$ is the product of the increasing factors $(1-sy)/(1-y)$
and $((1+y)/(1+sy))^3$. Thus the average of the increasing function
$(y/(1-y))^\alpha$ with weight $F(sy)$ is at least its average with
weight $w(y)$. This is Chebyshev's integral inequality, with the assertion
trivial if $F(sy)$ vanishes identically. The substitution $u=2y/(1+y)$
gives $w(y)\,dy=(1-u)\,du/2$, so
\[
  \frac{\int_0^1(y/(1-y))^\alpha w(y)\,dy}{\int_0^1 w(y)\,dy}
  =2^{1-\alpha}\mathrm B(1+\alpha,2-\alpha)
  =2^{-\alpha}\alpha(1-\alpha)\mathrm B(\alpha,1-\alpha).
\]
Substitution proves the lemma.
\end{proof}

\subsection{From logarithms to squared moduli}\label{sub:moduli}

\begin{proposition}\label{prop:moduli}
Let $P$ be a convex $n$-gon, $n\ge5$, and let $u_P$ solve $-\Delta u_P=1$
in $P$ with zero Dirichlet data. Fix $a\in P$ such that
$4\pi u_P(a)/|P|\ge1-5/n^3$. Let $f$ map the unit disk conformally onto
$P$ with $f(0)=a$ and set $h=f'/f'(0)$. Let $h_*(z)=(1-z^n)^{-2/n}$
with $h_*(0)=1$. Define $m_k$ by the expansion
$\log h(z)=2\sum_{k\ge1}m_k z^k/k$ with $\log h(0)=0$. For $0<x<1$ put
\begin{align*}
  D(x)&=\av{|h(\sqrt x\,\zeta)|^2-|h_*(\sqrt x\,\zeta)|^2},\\
  S(x)&=\sum_{k\ge1}\big(|m_k|^2-\mathbf1_{n\mid k}\big)\frac{x^k}{k^2},
  \qquad T(x)=\sum_{\substack{k\ge1\\ n\nmid k}}|m_k|^2\frac{x^k}{k^2},
\end{align*}
where $\av{\cdot}$ denotes the normalized arclength average
over $|\zeta|=1$. Then, for $q=e^{-24/25}$,
\begin{equation}\label{eq:moduli}
  D(x)\ge\frac32 S(x)\quad(0<x<1),\qquad
  D(x)\le\frac{28}{5}T(x)\quad(0<x\le q).
\end{equation}
\end{proposition}

\begin{proof}
For any real $X,Y$, Taylor's formula gives
\begin{equation}\label{eq:taylor}
  e^X-e^Y-e^Y(X-Y)=(X-Y)^2\int_0^1(1-t)e^{(1-t)Y+tX}\,dt.
\end{equation}
Fix $0<x<1$ and set $r=\sqrt x$. With $U,V,W$ as in \lemref{lem:monotone},
first take $X=U(\zeta)$ and $Y=V(\zeta)$ in \eqref{eq:taylor}. The
probability density $2(1-t)$ has mean $1/3$. Jensen's inequality,
\eqref{eq:bounds} and $e^V\ge2^{-4/5}$ therefore give
\[
  2\int_0^1(1-t)e^{(1-t)V+tU}\,dt
     \ge e^{(2V+U)/3}\ge(2^{-8/5}/6)^{1/3}>\frac38.
\]
Since $\alpha\le2/5$, we also have $2^{-\alpha}(1-\alpha)>3/8$.
\lemref{lem:linear} and \eqref{eq:UV} now give the cancellation
\[
  D(x)\ge\frac38\av{VW}+\frac{3}{16}\av{W^2}
    =\frac{3}{16}\av{U^2-V^2}=\frac32 S(x).
\]

For the reverse estimate at small radii, average $U$ over the rotations
through multiples of $2\pi/n$. The result is
\[
  U_0(\zeta)=\frac1n\sum_{j=0}^{n-1}U(e^{2\pi ij/n}\zeta)
       =-\frac4n\sum_i p_i\log|1-s\bar\xi_i^{\,n}\zeta^n|.
\]
By convexity of the exponential and rotation invariance,
$\av{e^{U_0}}\le\av{|h_*(r\zeta)|^2}$. Rotational averaging also gives
$\av{e^{U_0}(U-U_0)}=0$. For $x\le q$,
$e^{U_0}\le(1-q^{5/2})^{-4/5}<1.1$ and $e^U\le2$. Now take $X=U(\zeta)$
and $Y=U_0(\zeta)$ in \eqref{eq:taylor}. The chord bound for the
exponential gives
\[
  \int_0^1(1-t)e^{(1-t)U_0+tU}\,dt
     \le\frac{e^{U_0}}{3}+\frac{e^U}{6}\le\frac7{10}.
\]
Only the frequencies not divisible by $n$ occur in $U-U_0$. Parseval's
identity gives $D(x)\le(7/10)\av{(U-U_0)^2}=(28/5)T(x)$.
\end{proof}

\begin{proof}[Proof of \propref{prop:convex}]
It remains to consider \eqref{eq:near}. By \eqref{eq:Sint} and
\propref{prop:moduli}, $D\ge0$. Since $\gamma_n\ge\beta$ by
\lemref{lem:gamma}, the weight in \eqref{eq:deficit} can be replaced by
the smaller weight $\log(x/q)$. By \eqref{eq:moduli} and \lemref{lem:radial},
\begin{align*}
  A\bigl(\gamma_n-\R(P,a)\bigr)
    &\ge\frac32\int_q^1\log(x/q)S(x)\,dx
         -\frac{28}{5}\int_0^q\log(q/x)T(x)\,dx\\
    &\ge\left(6-\frac{28}{5}\right)\int_0^q\log(q/x)T(x)\,dx
      \ge\frac25\sum_{k=1}^{n-1}\omega_k|m_k|^2.
\end{align*}
Since $A\le25/23$, this proves \eqref{eq:convex}.
\end{proof}

\section{Equality and the order of the deficit}\label{sec:finish}

\begin{proof}[Proof of \thmref{th:main}]
Every simple polygon has at least three strictly convex vertices, since
the positive turns sum to at least $2\pi$ and each is less than $\pi$.
If $\ell(P)<n$, \propref{prop:fewer} gives strict inequality. In the
remaining case $P$ is a convex $n$-gon.

For $n\ge5$, \propref{prop:convex} gives $\R(P,a)\le\gamma_n$ for every
$a\in P$. Suppose $\R(P)=\gamma_n$ and choose $a\in P$ with
$u_P(a)=M(P)$. Then $\R(P,a)=\gamma_n$. For a Riemann map based at
this $a$, \propref{prop:convex} therefore gives
$m_1=\cdots=m_{n-1}=0$. Hence the rows of
\[
  \bigl(\sqrt{p_i}\,\xi_i^j\bigr)_{0\le j<n,\ 1\le i\le n}
\]
are orthonormal, so its columns are orthonormal as well. Their norms
give $p_i=1/n$, and their orthogonality gives $(\xi_i/\xi_l)^n=1$
for $i\ne l$. The prevertices are therefore equally spaced.
Formula \eqref{eq:sc} identifies the normalized derivative with $h_*$
up to rotation, so $P$ is regular and $a$ is its center.

For $n=3,4$, Rolling's comparison
\cite[Corollary~1.6 of the preprint]{Rolling} for the symmetric stable
process of index two gives, after a common time rescaling,
\[
  \Prob_a(\tau_P>t)\le\Prob_o(\tau_{R_n}>t)
     \qquad(a\in P,\ t>0).
\]
To see strictness for a nonregular $P$, let $\rho$ be the inradius
of $R_n$ and let $d$ be the least distance from $a$ to the side lines
of $P$. Triangulating from $a$ gives
\[
  d\,\Per(P)\le2|P|=\rho\,\Per(R_n).
\]
For triangles, Heron's formula and the arithmetic--geometric mean
inequality give $\Per(P)>\Per(R_n)$ unless $P$ is equilateral. For a
quadrilateral with consecutive side lengths $a_1,\ldots,a_4$, the two
diagonal triangulations give
\[
  4|P|\le(a_1+a_3)(a_2+a_4)\le\Per(P)^2/4.
\]
Equality requires four right angles and equal adjacent sides. Thus
$d<\rho$. Write $\overline\Phi$ for the standard Gaussian upper tail.
The reflection principle at the nearest side line of $P$ and the union
bound over all side lines of $R_n$ give
\[
  \Prob_a(\tau_P\le t)\ge2\overline\Phi(d/\sqrt t)
    >2n\overline\Phi(\rho/\sqrt t)\ge\Prob_o(\tau_{R_n}\le t)
\]
for all sufficiently small $t>0$, by the Gaussian tail asymptotic.
Integration in \eqref{eq:exit} at a maximizing point gives strict
inequality.

In every case the upper bound is the value at the center of $R_n$.
Applying the bound to $R_n$ itself proves that this value is its
maximum.
\end{proof}

\begin{proof}[Proof of \thmref{th:gap}]
\propref{prop:fewer} proves the lower bound. To see why the exponent
is sharp, first apply \thmref{th:main} to $R_{n-1}$. This gives
$\gamma_{n-1}<\gamma_n$, and \eqref{eq:asymptotics} shows that $\gamma_n$
increases to one with successive differences of order $n^{-4}$. We can
approximate $R_{n-1}$ by nonconvex $n$-gons.

Center $R_{n-1}$ at zero and move the midpoint of one side inward by
$\varepsilon$ along its normal. Replace the side by the two segments
joining its endpoints to the displaced midpoint. For small
$\varepsilon>0$ the resulting polygon $P_\varepsilon$ is simple and has
exactly one reflex vertex. If $\rho$ is the inradius of $R_{n-1}$, then
\[
  (1-\varepsilon/\rho)R_{n-1}\subseteq P_\varepsilon\subseteq R_{n-1},
\]
since the removed triangle lies in a boundary strip of width
$\varepsilon$. Scaling and domain monotonicity of the torsion function
squeeze $\R(P_\varepsilon)$ between $(1-\varepsilon/\rho)^2\gamma_{n-1}$
and $(1-\varepsilon/\rho)^{-2}\gamma_{n-1}$. Choosing
$\varepsilon=\rho n^{-5}$ for all sufficiently large $n$ and rescaling
to the prescribed area gives
\[
  \gamma_n-\R(P_\varepsilon)=\gamma_n-\gamma_{n-1}+O(n^{-5})
      =12\zeta(3)n^{-4}+O(n^{-5}).
\]
This proves optimality of the exponent.
\end{proof}

The best constant in \eqref{eq:gap} remains undetermined. The example
suggests a sharper question. For each $m\ge3$, is
\[
  \sup\{\R(P):P\text{ is a simple polygon with }\ell(P)\le m\}=\gamma_m\,?
\]
For the corresponding question about Sobolev quotients see
\cite[Question~20.1]{Wang}. \propref{prop:fewer} compares these polygons
with $R_{m+1}$. A comparison with $R_m$ would have to account for the
effect of reflex vertices at the scale of the gap between consecutive
regular polygons.

\Needspace{14\baselineskip}
\section*{Acknowledgments}
I am grateful to Professor~Qinfeng Li for proposing the problem studied
in this paper, and to Dr.~Hang Yang for writing the Lean code to formally
verify the results, which is available at
\url{https://github.com/hangyang0925-del/polygon-torsion-maximum-lean}.

\section*{Statement on the use of AI tools}
During the preparation of this manuscript, the author used ChatGPT
(OpenAI) to assist with language and exposition, as well as for exploratory
mathematical discussions to develop and refine potential lines of argument.
All mathematical statements, proofs, and computations in the final
manuscript were independently verified by the author, who takes full
responsibility for the content of the article.

\end{document}